\documentclass[11pt,reqno]{amsart}
\usepackage{amsmath,amssymb,amsthm}
\usepackage{microtype}
\usepackage{enumitem}
\usepackage{tikz}
\usetikzlibrary{decorations.pathreplacing}
\usepackage{adjustbox}
\usepackage[hidelinks]{hyperref}
\hypersetup{
  pdftitle={The hidden patterns of the simplest knot:
  a challenge for artificial intelligence},
  pdfauthor={Thiago de Paiva},
  pdfkeywords={unknot recognition, generalized T-links,
  braids, artificial intelligence}}
\usepackage[nameinlink,capitalise]{cleveref}

\newtheorem{theorem}{Theorem}[section]
\newtheorem{proposition}[theorem]{Proposition}
\newtheorem{corollary}[theorem]{Corollary}
\theoremstyle{definition}
\newtheorem{definition}[theorem]{Definition}
\newtheorem{problem}[theorem]{Problem}
\newtheorem{example}[theorem]{Example}
\crefname{problem}{Problem}{Problems}
\Crefname{problem}{Problem}{Problems}

\newcommand{\TL}{T}
\newcommand{\U}{\mathcal{U}}

\title[The hidden patterns of the simplest knot]{The hidden patterns of the simplest knot:
a challenge for artificial intelligence}
\author{Thiago de Paiva}
\address{Beijing International Center for Mathematical Research,
Peking University, Beijing 100871, China P.R.}
\email{thhiagodepaiva@gmail.com}

\begin{document}

\begin{abstract}
We draw attention to a classification problem that could lead to a new
polynomial-time algorithm for unknot recognition. For each $k\geq 1$,
we ask which lists of $k$ integer pairs
\[
                ((r_1,s_1),\ldots,(r_k,s_k))
\]
give rise to a generalized $T$-link that represents the unknot. We
seek an explicit description of these lists, for example through
families given by formulas or necessary and sufficient conditions
on the parameters. This formulation organises the general problem
of unknot recognition into a sequence of classification problems
indexed by the number of parameter pairs.

A theorem of de~Paiva and Liu states that the unknot can be
recognised from knot diagrams in deterministic time polynomial
in the number of crossings of the input diagram if and only if
a single deterministic algorithm decides membership in these
sets in time polynomial in the total number of strands and
crossings of the presented braid, uniformly in $k$.
This equivalence gives the classification of unknotted
generalized $T$-links particular significance.

Lee's classification of unknotted twisted torus knots
illustrates what such a description might look like.
A natural first step towards a general classification is to
formulate a plausible conjecture. Can one identify a pattern
in the parameters that explains the known examples and predicts
precisely which generalized $T$-links represent the unknot
for arbitrary $k$? Would such a classification admit a uniform
polynomial-time membership test?

Proving a classification and giving such a test would yield a
polynomial-time algorithm for recognising the unknot. Conversely,
a proof that no such uniform polynomial-time membership algorithm
exists would place unknot recognition outside~$\mathsf{P}$.
\end{abstract}

\maketitle

\section{Introduction}\label{sec:intro}

A round circle gives a crossing-free diagram of the unknot.
The same knot also has diagrams with arbitrarily many crossings,
and it can be difficult to tell from a diagram whether the
crossings can all be removed. Haken proved that this question
is decidable \cite{Haken}.

Recent work of He and Lunel illustrates how strongly a diagram
can conceal the triviality of the knot it represents. They give
procedures for constructing diagrams of the unknot that are hard
to simplify using Reidemeister moves, even when these are
supplemented by descending strand-pickup moves, and that resist
the simplification routines of Regina and SnapPy
\cite{HeLunelHardKnots}. Such examples motivate the search for
a structured representation in which triviality might be detected
through explicit conditions, without first simplifying the
original diagram.

The polynomial-time conversion of link diagrams into generalized
$T$-link presentations \cite{dePaivaLiuPoly} provides a framework
for studying topological properties of links in terms of integer
parameters. In this paper, we focus on the problem of explicitly
characterising the parameter lists that represent the unknot.
Our aim is to draw attention to this classification problem and
its connection with the existence of a polynomial-time algorithm
for unknot recognition.

By Alexander's theorem, every knot in $S^3$ is the closure of
a braid \cite{Alexander1923}. A generalized $T$-link presentation
describes a closed braid by a sequence of twisting blocks.

Write $\delta_r=\sigma_1\cdots\sigma_{r-1}$, where the
$\sigma_i$ are the standard Artin generators. For $k\geq 1$,
consider a list of integer pairs
\[
 \begin{gathered}
 P=((r_1,s_1),\ldots,(r_k,s_k)),\\
 2\leq r_1<\cdots<r_k,\qquad
 s_j>0\ (j<k),\qquad |s_k|\geq 2.
 \end{gathered}
\]
Let $T(P)$ be the closure, on $r_k$ strands, of
\[
              \delta_{r_1}^{s_1}\cdots\delta_{r_k}^{s_k},
\]
where the $j$th factor acts on the first $r_j$ strands.
For each $k\geq 1$, let $\mathcal U_k$ denote the set of all
such lists $P$ for which $T(P)$ is the unknot.
These are sets of presentations. A single knot admits infinitely
many distinct presentations of this form
\cite[Theorem~1.1]{dePaivaLiuInfinitely}.

What makes generalized $T$-links particularly useful for studying
unknot recognition? One of their most appealing features is the
amount of structure that can be imposed on a braid presentation
while retaining the full generality of the problem. The factors
of the braid act on nested sets of strands, each factor is a
power of a periodic braid on its own strands, and all negative
crossings, if any, are confined to the final factor. These
structural features persist regardless of the number of
parameter pairs.

Despite these restrictions, every link in $S^3$ admits a
generalized $T$-link presentation. de Paiva, Hui and
Rodr\'iguez Migueles established this universality using a
definition that allows an offset $d\geq 0$ recording additional
split unknot components
\cite[Definition~3.8 and Corollary~3.13]{dePaivaHuiRodriguez}.
de Paiva and Liu subsequently showed that every link, including
split links, admits a presentation with $d=0$
\cite[Theorem~1.1]{dePaivaLiuPoly}. Thus the list $P$ alone
suffices for the classification problem considered here.

This parametrisation gives rise to several natural classification
problems. For instance, one may ask which parameters determine
the geometric type of a non-trivial knot \cite{Thurston}.
Previous work has identified families of twisted torus knots
that are torus knots
\cite{LeeTorus2015,LeePositiveTorus2019,LeeDePaiva}
or cable knots \cite{LeePositiveCable2023}.
Lee also classified the composite twisted torus knots
\cite{LeeComposite2019}.
Other results concern satellite and hyperbolic twisted torus
knots and links
\cite{LeeSatellite2018,dePaivaEssentialSurfaces2022,dePaivaHyperbolic},
torus, satellite and hyperbolic $T$-links
\cite{dePaivaTorusLorenz2023,dePaivaLorenz,dePaivaPurcell,
dePaivaHyperbolicBraids2022},
and obstructions to representing satellite knots by positive
braids with full twists \cite{dePaivaSatelliteKnots2025}.
Chang, de~Paiva and Lan classified the unlinks among twisted
torus links \cite{ChangDePaivaLan}.
One can also ask which parameters give fibred or amphichiral knots.

These results illustrate the progress made in classifying
particular subfamilies of generalized $T$-links, especially
twisted torus knots. Since every knot in the 3-sphere admits a
generalized $T$-link presentation, it is natural to consider
the following broader classification problem:

\begin{center}
\textbf{Which generalized $\boldsymbol{T}$-links represent the unknot?}
\end{center}

An explicit answer is already available for a subfamily of
generalized $T$-links with two parameter pairs.
Lee's classification of unknotted twisted torus knots
\cite[Theorem~1.1]{LeeUnknotted} determines precisely which
lists of the form
\[
                    ((r,rt),(R,-q)),
\]
where $2\leq r<R$, $t\geq 1$ and $q\geq 2$, represent the
unknot. The resulting families exhibit a variety of arithmetic
patterns, including linear relations, parity conditions and
consecutive Fibonacci numbers. For instance, if $F_n$ denotes
the $n$th Fibonacci number, with $F_1=F_2=1$, then
\[
             ((F_n,F_n),(F_{n+1},-F_{n-1})),
             \qquad n\geq 4,
\]
represents the unknot. In \cref{sec:problem}, we express the
relevant part of Lee's classification in generalized $T$-link
parameters.

Arithmetic relations of this kind may be difficult to discern
from knot diagrams, yet they can be remarkably simple to test
directly on the parameters, without expanding the corresponding
braids. It is natural to ask whether the patterns observed in
presentations with a small number of parameter pairs are
manifestations of a more general principle that extends to
arbitrarily many pairs.

The algorithmic significance of this question depends on the
cost of passing between knot diagrams and parameter lists.
de~Paiva and Liu
\cite[Theorem~9.1 and Proposition~10.1]{dePaivaLiuPoly} showed
that a knot diagram $D$ with $c(D)$ crossings can be converted
into a generalized $T$-link presentation $P$ of the same knot
in time polynomial in $c(D)+1$. Moreover, the size
\[
                 |P|=r_k+\sum_{j=1}^k(r_j-1)|s_j|,
\]
which counts the total number of strands and crossings of the
presented braid, is bounded by a polynomial in $c(D)+1$.
Conversely, expanding and closing this braid takes time
polynomial in $|P|$.

Consequently, the unknot can be recognised from arbitrary knot
diagrams in deterministic polynomial time if and only if there
exists a single deterministic algorithm that decides membership
in $\mathcal U_k$ in time polynomial in $|P|$, with a bound
uniform in $k$ \cite[Theorem~10.2]{dePaivaLiuPoly}.

This equivalence gives the classification problem particular
significance. It leaves open the possibility that the arithmetic
and combinatorial structure of generalized $T$-link parameters
may lead to a new algorithm for unknot recognition.

\begin{center}
\textbf{Can one characterise the sets $\boldsymbol{\mathcal U_k}$
by explicit conditions on the parameters?}
\end{center}

If these conditions can be tested in time polynomial in $|P|$,
uniformly in $k$, such a classification would yield a deterministic
polynomial-time algorithm for unknot recognition.

A further advantage of this formulation is that it allows
the general problem of unknot recognition to be organised
into a sequence of classification problems indexed by the
number of parameter pairs. For each fixed $k$, an explicit
description of $\mathcal U_k$ would settle the recognition
problem for all presentations with exactly $k$ pairs,
regardless of the magnitude of their parameters.
Each such classification would constitute a mathematical
result in its own right and could provide insight into
the classification for larger values of $k$.
This suggests a systematic approach to unknot recognition
in which individual classification problems are investigated
progressively, with the ultimate aim of identifying general
principles that remain valid for arbitrary $k$.

A natural first step is to formulate a plausible mathematical
conjecture. Existing algorithms for unknot recognition allow us
to determine whether any given parameter list represents the
unknot. The challenge is to identify a common rule that accounts
for all such presentations, including those with more parameter
pairs than the examples used to formulate the rule.

The availability of algorithms for verifying individual cases
makes this problem particularly suitable for computer-assisted
mathematical discovery. Artificial intelligence may help
identify patterns in large collections of certified examples,
suggest explicit conditions on the parameters and guide the
search for counterexamples. A presentation of the unknot may
reveal a missing family, while a presentation of a non-trivial
knot may show that a proposed condition is too broad. Such
counterexamples may in turn suggest refinements of the proposed
classification.

Previous applications of computer-assisted mathematical
discovery include the generation of conjectures
\cite{Fajtlowicz,Davies,Raayoni}, the search for
counterexamples \cite{Wagner} and the construction of explicit
examples \cite{FunSearch}. In knot theory, Gukov et~al.\
\cite{Gukov} used machine learning to classify and simplify
braid words. In \cref{sec:strong}, we discuss how to assess
the plausibility of a proposed classification before attempting
a proof.

\section{Knots, closed braids and generalized T-links}\label{sec:background}

In this section we recall how a list of integer pairs gives a link in $S^3$. We fix our conventions for closed braids and recall why every link has a presentation of this form.

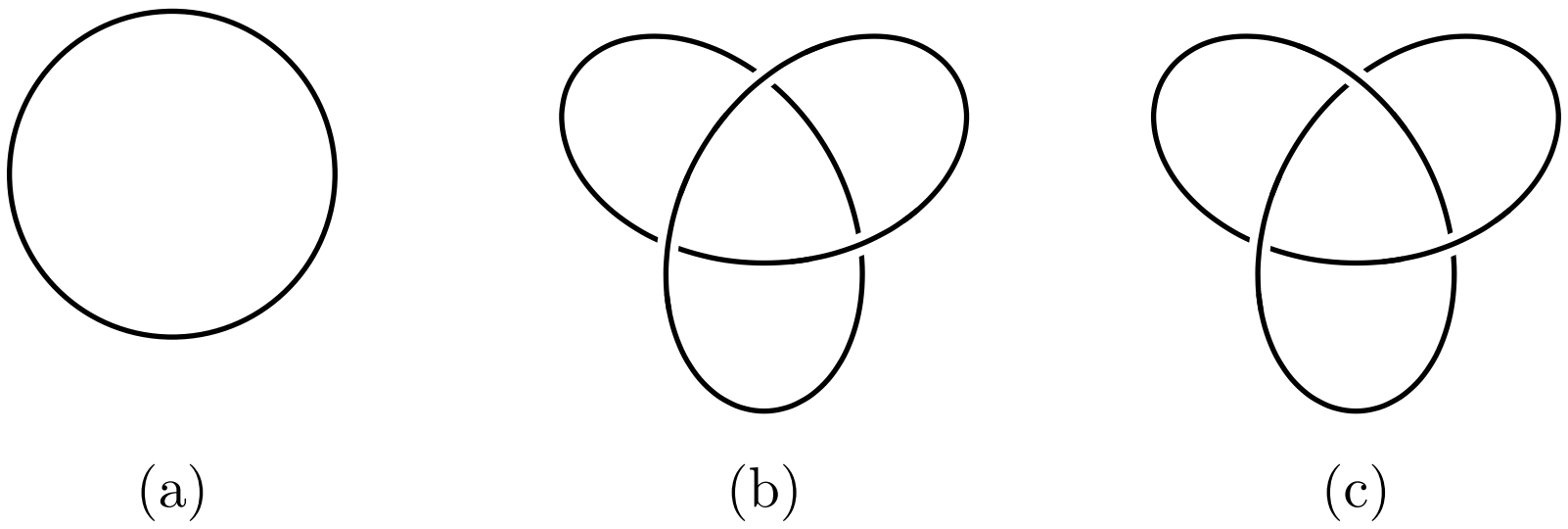
\begin{figure}[ht]
\centering
\begin{adjustbox}{max width=\linewidth}
\begin{tikzpicture}
\draw[line width=1pt] (0,0.1) circle (1.1);
\node at (0,-2.05) {(a)};
\draw[line width=1pt] plot[smooth cycle,tension=0.5] coordinates {(4,-0.5) (4.105,-0.497) (4.209,-0.488) (4.311,-0.473) (4.412,-0.451) (4.511,-0.424) (4.606,-0.392) (4.698,-0.354) (4.786,-0.312) (4.869,-0.264) (4.947,-0.212) (5.019,-0.157) (5.085,-0.098) (5.145,-0.036) (5.199,0.029) (5.245,0.095) (5.284,0.163) (5.316,0.232) (5.34,0.302) (5.357,0.371) (5.366,0.439) (5.368,0.506) (5.361,0.571) (5.348,0.634) (5.327,0.694) (5.299,0.75) (5.264,0.802) (5.223,0.85) (5.175,0.893) (5.122,0.931) (5.063,0.964) (5,0.99) (4.931,1.01) (4.859,1.023) (4.784,1.03) (4.705,1.03) (4.624,1.024) (4.542,1.01) (4.458,0.989) (4.374,0.961) (4.289,0.926) (4.206,0.884) (4.123,0.836) (4.042,0.782) (3.964,0.721) (3.888,0.655) (3.815,0.583) (3.746,0.506) (3.682,0.425) (3.622,0.339) (3.567,0.25) (3.517,0.158) (3.473,0.063) (3.435,-0.033) (3.403,-0.131) (3.377,-0.23) (3.357,-0.329) (3.344,-0.427) (3.337,-0.525) (3.337,-0.62) (3.343,-0.714) (3.355,-0.804) (3.373,-0.891) (3.397,-0.974) (3.426,-1.052) (3.46,-1.126) (3.5,-1.194) (3.543,-1.256) (3.591,-1.312) (3.643,-1.361) (3.697,-1.403) (3.755,-1.437) (3.814,-1.465) (3.875,-1.484) (3.937,-1.496) (4,-1.5) (4.063,-1.496) (4.125,-1.484) (4.186,-1.465) (4.245,-1.437) (4.303,-1.403) (4.357,-1.361) (4.409,-1.312) (4.457,-1.256) (4.5,-1.194) (4.54,-1.126) (4.574,-1.052) (4.603,-0.974) (4.627,-0.891) (4.645,-0.804) (4.657,-0.714) (4.663,-0.62) (4.663,-0.525) (4.656,-0.427) (4.643,-0.329) (4.623,-0.23) (4.597,-0.131) (4.565,-0.033) (4.527,0.063) (4.483,0.158) (4.433,0.25) (4.378,0.339) (4.318,0.425) (4.254,0.506) (4.185,0.583) (4.112,0.655) (4.036,0.721) (3.958,0.782) (3.877,0.836) (3.794,0.884) (3.711,0.926) (3.626,0.961) (3.542,0.989) (3.458,1.01) (3.376,1.024) (3.295,1.03) (3.216,1.03) (3.141,1.023) (3.069,1.01) (3,0.99) (2.937,0.964) (2.878,0.931) (2.825,0.893) (2.777,0.85) (2.736,0.802) (2.701,0.75) (2.673,0.694) (2.652,0.634) (2.639,0.571) (2.632,0.506) (2.634,0.439) (2.643,0.371) (2.66,0.302) (2.684,0.232) (2.716,0.163) (2.755,0.095) (2.801,0.029) (2.855,-0.036) (2.915,-0.098) (2.981,-0.157) (3.053,-0.212) (3.131,-0.264) (3.214,-0.312) (3.302,-0.354) (3.394,-0.392) (3.489,-0.424) (3.588,-0.451) (3.689,-0.473) (3.791,-0.488) (3.895,-0.497)};
\draw[white,line width=4.2pt] plot[smooth,tension=0.5] coordinates {(4.318,-0.471) (4.387,-0.457) (4.456,-0.44) (4.523,-0.421) (4.588,-0.399) (4.652,-0.374) (4.715,-0.347) (4.775,-0.317) (4.833,-0.285) (4.889,-0.252) (4.942,-0.216)};
\draw[line width=1pt] plot[smooth,tension=0.5] coordinates {(4.18,-0.491) (4.262,-0.481) (4.344,-0.466) (4.423,-0.449) (4.502,-0.427) (4.578,-0.402) (4.652,-0.374) (4.724,-0.342) (4.793,-0.307) (4.86,-0.27) (4.922,-0.229) (4.982,-0.186) (5.038,-0.141)};
\draw[white,line width=4.2pt] plot[smooth,tension=0.5] coordinates {(3.433,-0.039) (3.41,-0.107) (3.391,-0.174) (3.374,-0.242) (3.361,-0.31) (3.35,-0.378) (3.342,-0.446) (3.338,-0.513) (3.336,-0.579) (3.338,-0.644) (3.342,-0.708)};
\draw[line width=1pt] plot[smooth,tension=0.5] coordinates {(3.485,0.089) (3.453,0.013) (3.424,-0.064) (3.4,-0.142) (3.379,-0.221) (3.363,-0.3) (3.35,-0.378) (3.342,-0.456) (3.337,-0.533) (3.337,-0.61) (3.34,-0.684) (3.348,-0.757) (3.359,-0.828)};
\draw[white,line width=4.2pt] plot[smooth,tension=0.5] coordinates {(4.279,0.921) (4.221,0.893) (4.164,0.861) (4.108,0.826) (4.052,0.789) (3.998,0.748) (3.944,0.705) (3.892,0.659) (3.842,0.61) (3.793,0.559) (3.746,0.506)};
\draw[line width=1pt] plot[smooth,tension=0.5] coordinates {(4.392,0.967) (4.324,0.941) (4.257,0.911) (4.191,0.876) (4.125,0.838) (4.061,0.795) (3.998,0.748) (3.936,0.698) (3.876,0.644) (3.819,0.586) (3.764,0.526) (3.711,0.462) (3.661,0.396)};
\node at (4,-2.05) {(b)};
\draw[line width=1pt] plot[smooth cycle,tension=0.5] coordinates {(8,-0.5) (8.105,-0.497) (8.209,-0.488) (8.311,-0.473) (8.412,-0.451) (8.511,-0.424) (8.606,-0.392) (8.698,-0.354) (8.786,-0.312) (8.869,-0.264) (8.947,-0.212) (9.019,-0.157) (9.085,-0.098) (9.145,-0.036) (9.199,0.029) (9.245,0.095) (9.284,0.163) (9.316,0.232) (9.34,0.302) (9.357,0.371) (9.366,0.439) (9.368,0.506) (9.361,0.571) (9.348,0.634) (9.327,0.694) (9.299,0.75) (9.264,0.802) (9.223,0.85) (9.175,0.893) (9.122,0.931) (9.063,0.964) (9,0.99) (8.931,1.01) (8.859,1.023) (8.784,1.03) (8.705,1.03) (8.624,1.024) (8.542,1.01) (8.458,0.989) (8.374,0.961) (8.289,0.926) (8.206,0.884) (8.123,0.836) (8.042,0.782) (7.964,0.721) (7.888,0.655) (7.815,0.583) (7.746,0.506) (7.682,0.425) (7.622,0.339) (7.567,0.25) (7.517,0.158) (7.473,0.063) (7.435,-0.033) (7.403,-0.131) (7.377,-0.23) (7.357,-0.329) (7.344,-0.427) (7.337,-0.525) (7.337,-0.62) (7.343,-0.714) (7.355,-0.804) (7.373,-0.891) (7.397,-0.974) (7.426,-1.052) (7.46,-1.126) (7.5,-1.194) (7.543,-1.256) (7.591,-1.312) (7.643,-1.361) (7.697,-1.403) (7.755,-1.437) (7.814,-1.465) (7.875,-1.484) (7.937,-1.496) (8,-1.5) (8.063,-1.496) (8.125,-1.484) (8.186,-1.465) (8.245,-1.437) (8.303,-1.403) (8.357,-1.361) (8.409,-1.312) (8.457,-1.256) (8.5,-1.194) (8.54,-1.126) (8.574,-1.052) (8.603,-0.974) (8.627,-0.891) (8.645,-0.804) (8.657,-0.714) (8.663,-0.62) (8.663,-0.525) (8.656,-0.427) (8.643,-0.329) (8.623,-0.23) (8.597,-0.131) (8.565,-0.033) (8.527,0.063) (8.483,0.158) (8.433,0.25) (8.378,0.339) (8.318,0.425) (8.254,0.506) (8.185,0.583) (8.112,0.655) (8.036,0.721) (7.958,0.782) (7.877,0.836) (7.794,0.884) (7.711,0.926) (7.626,0.961) (7.542,0.989) (7.458,1.01) (7.376,1.024) (7.295,1.03) (7.216,1.03) (7.141,1.023) (7.069,1.01) (7,0.99) (6.937,0.964) (6.878,0.931) (6.825,0.893) (6.777,0.85) (6.736,0.802) (6.701,0.75) (6.673,0.694) (6.652,0.634) (6.639,0.571) (6.632,0.506) (6.634,0.439) (6.643,0.371) (6.66,0.302) (6.684,0.232) (6.716,0.163) (6.755,0.095) (6.801,0.029) (6.855,-0.036) (6.915,-0.098) (6.981,-0.157) (7.053,-0.212) (7.131,-0.264) (7.214,-0.312) (7.302,-0.354) (7.394,-0.392) (7.489,-0.424) (7.588,-0.451) (7.689,-0.473) (7.791,-0.488) (7.895,-0.497)};
\draw[white,line width=4.2pt] plot[smooth,tension=0.5] coordinates {(8.318,-0.471) (8.387,-0.457) (8.456,-0.44) (8.523,-0.421) (8.588,-0.399) (8.652,-0.374) (8.715,-0.347) (8.775,-0.317) (8.833,-0.285) (8.889,-0.252) (8.942,-0.216)};
\draw[line width=1pt] plot[smooth,tension=0.5] coordinates {(8.18,-0.491) (8.262,-0.481) (8.344,-0.466) (8.423,-0.449) (8.502,-0.427) (8.578,-0.402) (8.652,-0.374) (8.724,-0.342) (8.793,-0.307) (8.86,-0.27) (8.922,-0.229) (8.982,-0.186) (9.038,-0.141)};
\draw[white,line width=4.2pt] plot[smooth,tension=0.5] coordinates {(7.433,-0.039) (7.41,-0.107) (7.391,-0.174) (7.374,-0.242) (7.361,-0.31) (7.35,-0.378) (7.342,-0.446) (7.338,-0.513) (7.336,-0.579) (7.338,-0.644) (7.342,-0.708)};
\draw[line width=1pt] plot[smooth,tension=0.5] coordinates {(7.485,0.089) (7.453,0.013) (7.424,-0.064) (7.4,-0.142) (7.379,-0.221) (7.363,-0.3) (7.35,-0.378) (7.342,-0.456) (7.337,-0.533) (7.337,-0.61) (7.34,-0.684) (7.348,-0.757) (7.359,-0.828)};
\draw[white,line width=4.2pt] plot[smooth,tension=0.5] coordinates {(8.249,0.511) (8.202,0.564) (8.153,0.615) (8.103,0.663) (8.051,0.709) (7.997,0.752) (7.943,0.792) (7.887,0.83) (7.831,0.864) (7.774,0.895) (7.716,0.923)};
\draw[line width=1pt] plot[smooth,tension=0.5] coordinates {(8.335,0.401) (8.285,0.467) (8.232,0.531) (8.177,0.591) (8.119,0.648) (8.059,0.702) (7.997,0.752) (7.934,0.798) (7.869,0.841) (7.804,0.879) (7.737,0.913) (7.67,0.943) (7.603,0.969)};
\node at (8,-2.05) {(c)};
\end{tikzpicture}
\end{adjustbox}
\caption{The crossing-free unknot diagram (a), a three-crossing diagram of the unknot (b), and a trefoil diagram (c). Diagrams (b) and (c) differ at a single crossing.}
\label{fig:knots}
\end{figure}

A \emph{link} in $S^3$ is a nonempty finite collection of disjoint smoothly embedded circles, considered up to ambient isotopy. A link with one component is a \emph{knot}, and the \emph{unknot} is the knot represented by a round circle. A diagram of a link records a regular projection to the plane and specifies which arc passes over the other at each crossing. For example, the first two diagrams in \cref{fig:knots} represent the unknot, while changing one crossing in the second gives the trefoil.

\begin{figure}[ht]
\centering
\begin{adjustbox}{max width=\linewidth}
\begin{tikzpicture}[line width=0.9pt]
\draw (0,0) .. controls (0.05,0.5) and (0.05,1.0) .. (0,1.5);
\draw[<->,line width=0.5pt] (0.45,0.75)--(0.95,0.75);
\draw (1.35,0) .. controls (1.35,0.9) and (2.35,1.35) .. (2.35,0.75);
\draw[white,line width=3.6pt] (2.35,0.75) .. controls (2.35,0.15) and (1.35,0.6) .. (1.35,1.5);
\draw (2.35,0.75) .. controls (2.35,0.15) and (1.35,0.6) .. (1.35,1.5);
\node at (1.1,-0.5) {I};
\draw (5.05,0) .. controls (3.95,0.5) and (3.95,1.0) .. (5.05,1.5);
\draw[white,line width=3.6pt] (4.2,0) .. controls (5.3,0.5) and (5.3,1.0) .. (4.2,1.5);
\draw (4.2,0) .. controls (5.3,0.5) and (5.3,1.0) .. (4.2,1.5);
\draw[<->,line width=0.5pt] (5.45,0.75)--(5.95,0.75);
\draw (6.3,0) .. controls (6.6,0.5) and (6.6,1.0) .. (6.3,1.5);
\draw (7.15,0) .. controls (6.85,0.5) and (6.85,1.0) .. (7.15,1.5);
\node at (5.7,-0.5) {II};
\draw (8.8,0.38)--(10.5,0.38);
\draw[white,line width=3.6pt] (8.9,1.5)--(10.4,0);
\draw (8.9,1.5)--(10.4,0);
\draw[white,line width=3.6pt] (8.9,0)--(10.4,1.5);
\draw (8.9,0)--(10.4,1.5);
\draw (11.25,1.12)--(12.95,1.12);
\draw[white,line width=3.6pt] (11.35,1.5)--(12.85,0);
\draw (11.35,1.5)--(12.85,0);
\draw[white,line width=3.6pt] (11.35,0)--(12.85,1.5);
\draw (11.35,0)--(12.85,1.5);
\draw[<->,line width=0.5pt] (10.65,0.75)--(11.1,0.75);
\node at (10.9,-0.5) {III};
\end{tikzpicture}
\end{adjustbox}
\caption{The three Reidemeister moves.}
\label{fig:reid}
\end{figure}
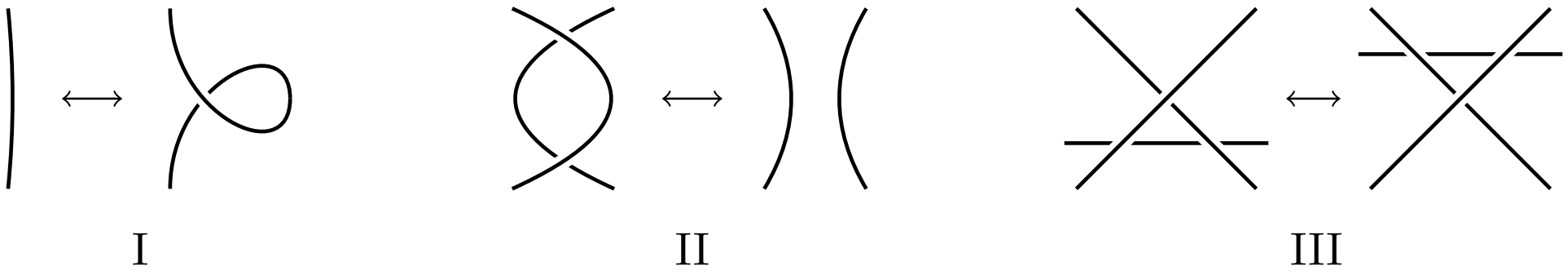

Reidemeister's theorem \cite{Reidemeister} says that two diagrams represent the same link precisely when a finite sequence of planar isotopies and the three moves in \cref{fig:reid} takes one diagram to the other. Thus a sequence of moves taking a diagram to a circle shows that the diagram represents the unknot. One can also show that a knot is non-trivial by finding an invariant whose value differs from its value on the unknot. We refer to \cite{Adams,KasselTuraev} for further background.

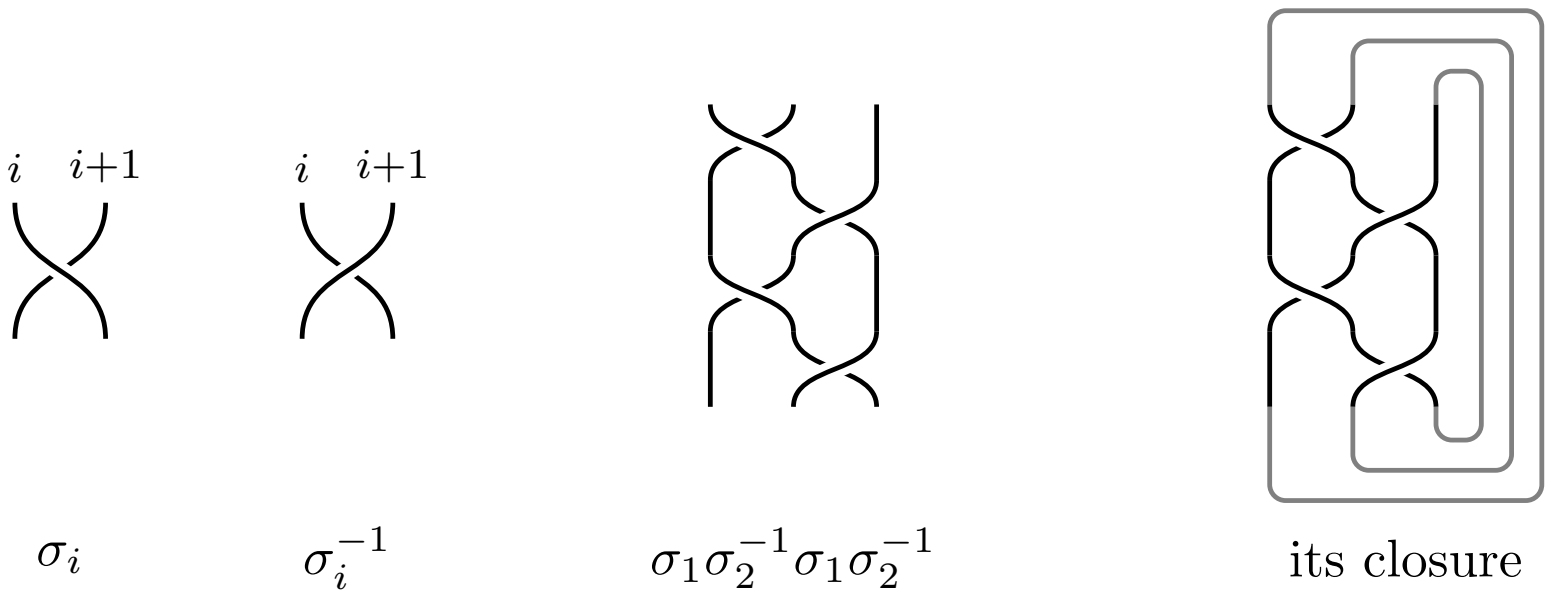
\begin{figure}[ht]
\centering
\begin{adjustbox}{max width=\linewidth}
\begin{tikzpicture}
\draw[line width=0.9pt] (0.6,-0.1) .. controls (0.6,-0.595) and (0,-0.505) .. (0,-1);
\draw[white,line width=3.6pt] (0,-0.1) .. controls (0,-0.595) and (0.6,-0.505) .. (0.6,-1);
\draw[line width=0.9pt] (0,-0.1) .. controls (0,-0.595) and (0.6,-0.505) .. (0.6,-1);
\node[font=\small] at (0.3,-2.45) {$\sigma_i$};
\node[above,font=\scriptsize] at (0,-0.1) {$i$}; \node[above,font=\scriptsize] at (0.6,-0.1) {$i{+}1$};
\draw[line width=0.9pt] (1.9,-0.1) .. controls (1.9,-0.595) and (2.5,-0.505) .. (2.5,-1);
\draw[white,line width=3.6pt] (2.5,-0.1) .. controls (2.5,-0.595) and (1.9,-0.505) .. (1.9,-1);
\draw[line width=0.9pt] (2.5,-0.1) .. controls (2.5,-0.595) and (1.9,-0.505) .. (1.9,-1);
\node[font=\small] at (2.2,-2.45) {$\sigma_i^{-1}$};
\node[above,font=\scriptsize] at (1.9,-0.1) {$i$}; \node[above,font=\scriptsize] at (2.5,-0.1) {$i{+}1$};
\draw[line width=0.9pt] (5.7,0.55)--(5.7,0.05);
\draw[line width=0.9pt] (5.15,0.55) .. controls (5.15,0.275) and (4.6,0.325) .. (4.6,0.05);
\draw[white,line width=3.6pt] (4.6,0.55) .. controls (4.6,0.275) and (5.15,0.325) .. (5.15,0.05);
\draw[line width=0.9pt] (4.6,0.55) .. controls (4.6,0.275) and (5.15,0.325) .. (5.15,0.05);
\draw[line width=0.9pt] (4.6,0.05)--(4.6,-0.45);
\draw[line width=0.9pt] (5.15,0.05) .. controls (5.15,-0.225) and (5.7,-0.175) .. (5.7,-0.45);
\draw[white,line width=3.6pt] (5.7,0.05) .. controls (5.7,-0.225) and (5.15,-0.175) .. (5.15,-0.45);
\draw[line width=0.9pt] (5.7,0.05) .. controls (5.7,-0.225) and (5.15,-0.175) .. (5.15,-0.45);
\draw[line width=0.9pt] (5.7,-0.45)--(5.7,-0.95);
\draw[line width=0.9pt] (5.15,-0.45) .. controls (5.15,-0.725) and (4.6,-0.675) .. (4.6,-0.95);
\draw[white,line width=3.6pt] (4.6,-0.45) .. controls (4.6,-0.725) and (5.15,-0.675) .. (5.15,-0.95);
\draw[line width=0.9pt] (4.6,-0.45) .. controls (4.6,-0.725) and (5.15,-0.675) .. (5.15,-0.95);
\draw[line width=0.9pt] (4.6,-0.95)--(4.6,-1.45);
\draw[line width=0.9pt] (5.15,-0.95) .. controls (5.15,-1.225) and (5.7,-1.175) .. (5.7,-1.45);
\draw[white,line width=3.6pt] (5.7,-0.95) .. controls (5.7,-1.225) and (5.15,-1.175) .. (5.15,-1.45);
\draw[line width=0.9pt] (5.7,-0.95) .. controls (5.7,-1.225) and (5.15,-1.175) .. (5.15,-1.45);
\node[font=\small] at (5.15,-2.45) {$\sigma_1\sigma_2^{-1}\sigma_1\sigma_2^{-1}$};
\draw[line width=0.9pt] (9.4,0.55)--(9.4,0.05);
\draw[line width=0.9pt] (8.85,0.55) .. controls (8.85,0.275) and (8.3,0.325) .. (8.3,0.05);
\draw[white,line width=3.6pt] (8.3,0.55) .. controls (8.3,0.275) and (8.85,0.325) .. (8.85,0.05);
\draw[line width=0.9pt] (8.3,0.55) .. controls (8.3,0.275) and (8.85,0.325) .. (8.85,0.05);
\draw[line width=0.9pt] (8.3,0.05)--(8.3,-0.45);
\draw[line width=0.9pt] (8.85,0.05) .. controls (8.85,-0.225) and (9.4,-0.175) .. (9.4,-0.45);
\draw[white,line width=3.6pt] (9.4,0.05) .. controls (9.4,-0.225) and (8.85,-0.175) .. (8.85,-0.45);
\draw[line width=0.9pt] (9.4,0.05) .. controls (9.4,-0.225) and (8.85,-0.175) .. (8.85,-0.45);
\draw[line width=0.9pt] (9.4,-0.45)--(9.4,-0.95);
\draw[line width=0.9pt] (8.85,-0.45) .. controls (8.85,-0.725) and (8.3,-0.675) .. (8.3,-0.95);
\draw[white,line width=3.6pt] (8.3,-0.45) .. controls (8.3,-0.725) and (8.85,-0.675) .. (8.85,-0.95);
\draw[line width=0.9pt] (8.3,-0.45) .. controls (8.3,-0.725) and (8.85,-0.675) .. (8.85,-0.95);
\draw[line width=0.9pt] (8.3,-0.95)--(8.3,-1.45);
\draw[line width=0.9pt] (8.85,-0.95) .. controls (8.85,-1.225) and (9.4,-1.175) .. (9.4,-1.45);
\draw[white,line width=3.6pt] (9.4,-0.95) .. controls (9.4,-1.225) and (8.85,-1.175) .. (8.85,-1.45);
\draw[line width=0.9pt] (9.4,-0.95) .. controls (9.4,-1.225) and (8.85,-1.175) .. (8.85,-1.45);
\draw[line width=0.9pt,gray,rounded corners=3pt] (8.3,-1.45)--(8.3,-2.07)--(10.1,-2.07)--(10.1,1.17)--(8.3,1.17)--(8.3,0.55);
\draw[line width=0.9pt,gray,rounded corners=3pt] (8.85,-1.45)--(8.85,-1.87)--(9.9,-1.87)--(9.9,0.97)--(8.85,0.97)--(8.85,0.55);
\draw[line width=0.9pt,gray,rounded corners=3pt] (9.4,-1.45)--(9.4,-1.67)--(9.7,-1.67)--(9.7,0.77)--(9.4,0.77)--(9.4,0.55);
\node[font=\small] at (9.2,-2.45) {its closure};
\end{tikzpicture}
\end{adjustbox}
\caption{The Artin generators $\sigma_i$ and $\sigma_i^{-1}$, the three-strand braid $(\sigma_1\sigma_2^{-1})^2$ read from top to bottom, and its closure, the figure-eight knot.}
\label{fig:braids}
\end{figure}

We will use diagrams that come from braids. Fix $n$ marked points in a disk $D^2$. A braid on $n$ strands consists of $n$ disjoint arcs in $D^2\times[0,1]$ joining the marked points on the two ends, with each arc strictly monotone in the interval coordinate. We consider braids up to braid isotopy fixing their endpoints. Stacking gives the product in the braid group $B_n$. For $1\le i<n$, let $\sigma_i$ be the braid in which the strand in position $i$ passes over the strand in position $i+1$, as in \cref{fig:braids}. Reading products from top to bottom, we use the Artin presentation \cite{Artin} with generators $\sigma_1,\ldots,\sigma_{n-1}$ and relations
\[
\begin{aligned}
\sigma_i\sigma_j&=\sigma_j\sigma_i && (|i-j|\ge2),\\
\sigma_i\sigma_{i+1}\sigma_i&=\sigma_{i+1}\sigma_i\sigma_{i+1} && (1\le i<n-1).
\end{aligned}
\]
The \emph{closure} $\widehat\beta$ of a braid $\beta$ is obtained by joining each lower endpoint to the upper endpoint in the same position by the usual arcs outside the braid. Following a strand until it closes shows that the components of $\widehat\beta$ correspond to the cycles of the permutation induced by $\beta$. In particular, the closure is a knot if and only if this permutation has a single cycle.

Alexander proved that every oriented link is the closure of a braid \cite{Alexander1923}. The Yamada--Vogel construction produces a braid from a diagram~\cite{Yamada,Vogel}. Markov's theorem \cite{Markov} tells us when two braids give the same oriented link. Their closures are isotopic if and only if the braids are related by conjugations, stabilisations and destabilisations. Here a stabilisation takes $\beta\in B_n$ to $\beta\sigma_n^{\pm1}\in B_{n+1}$, and a destabilisation is the reverse move.

For $r\ge2$, let $\delta_r=\sigma_1\cdots\sigma_{r-1}\in B_r$. Its first strand crosses over the other $r-1$ strands in order, and $\delta_r^r$ is a positive full twist. The closure of $\delta_r^s$ on $r$ strands is the torus link $\TL(r,s)$. It is a knot exactly when $\gcd(r,s)=1$, and it is the unknot exactly when $|s|=1$. Birman and Kofman \cite{BirmanKofman} considered products of such braids with increasing widths and positive exponents. They called their closures T-links and showed that these are precisely the Lorenz links of Birman and Williams \cite{BirmanWilliams}. Allowing the last exponent to be negative gives the extension used here.

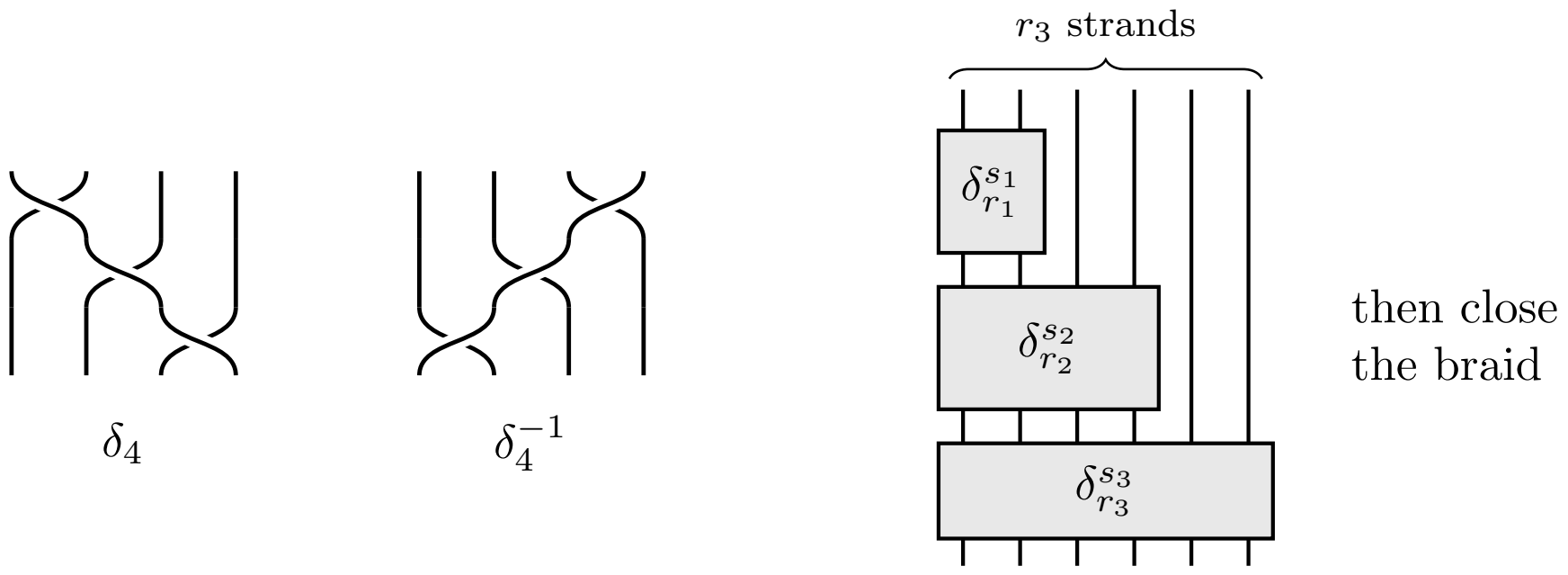
\begin{figure}[ht]
\centering
\begin{adjustbox}{max width=\linewidth}
\begin{tikzpicture}
\draw[line width=0.9pt] (1.1,0)--(1.1,-0.5);
\draw[line width=0.9pt] (1.65,0)--(1.65,-0.5);
\draw[line width=0.9pt] (0.55,0) .. controls (0.55,-0.275) and (0,-0.225) .. (0,-0.5);
\draw[white,line width=3.6pt] (0,0) .. controls (0,-0.275) and (0.55,-0.225) .. (0.55,-0.5);
\draw[line width=0.9pt] (0,0) .. controls (0,-0.275) and (0.55,-0.225) .. (0.55,-0.5);
\draw[line width=0.9pt] (0,-0.5)--(0,-1);
\draw[line width=0.9pt] (1.65,-0.5)--(1.65,-1);
\draw[line width=0.9pt] (1.1,-0.5) .. controls (1.1,-0.775) and (0.55,-0.725) .. (0.55,-1);
\draw[white,line width=3.6pt] (0.55,-0.5) .. controls (0.55,-0.775) and (1.1,-0.725) .. (1.1,-1);
\draw[line width=0.9pt] (0.55,-0.5) .. controls (0.55,-0.775) and (1.1,-0.725) .. (1.1,-1);
\draw[line width=0.9pt] (0,-1)--(0,-1.5);
\draw[line width=0.9pt] (0.55,-1)--(0.55,-1.5);
\draw[line width=0.9pt] (1.65,-1) .. controls (1.65,-1.275) and (1.1,-1.225) .. (1.1,-1.5);
\draw[white,line width=3.6pt] (1.1,-1) .. controls (1.1,-1.275) and (1.65,-1.225) .. (1.65,-1.5);
\draw[line width=0.9pt] (1.1,-1) .. controls (1.1,-1.275) and (1.65,-1.225) .. (1.65,-1.5);
\node[font=\small] at (0.82,-2.0) {$\delta_4$};
\draw[line width=0.9pt] (3,0)--(3,-0.5);
\draw[line width=0.9pt] (3.55,0)--(3.55,-0.5);
\draw[line width=0.9pt] (4.1,0) .. controls (4.1,-0.275) and (4.65,-0.225) .. (4.65,-0.5);
\draw[white,line width=3.6pt] (4.65,0) .. controls (4.65,-0.275) and (4.1,-0.225) .. (4.1,-0.5);
\draw[line width=0.9pt] (4.65,0) .. controls (4.65,-0.275) and (4.1,-0.225) .. (4.1,-0.5);
\draw[line width=0.9pt] (3,-0.5)--(3,-1);
\draw[line width=0.9pt] (4.65,-0.5)--(4.65,-1);
\draw[line width=0.9pt] (3.55,-0.5) .. controls (3.55,-0.775) and (4.1,-0.725) .. (4.1,-1);
\draw[white,line width=3.6pt] (4.1,-0.5) .. controls (4.1,-0.775) and (3.55,-0.725) .. (3.55,-1);
\draw[line width=0.9pt] (4.1,-0.5) .. controls (4.1,-0.775) and (3.55,-0.725) .. (3.55,-1);
\draw[line width=0.9pt] (4.1,-1)--(4.1,-1.5);
\draw[line width=0.9pt] (4.65,-1)--(4.65,-1.5);
\draw[line width=0.9pt] (3,-1) .. controls (3,-1.275) and (3.55,-1.225) .. (3.55,-1.5);
\draw[white,line width=3.6pt] (3.55,-1) .. controls (3.55,-1.275) and (3,-1.225) .. (3,-1.5);
\draw[line width=0.9pt] (3.55,-1) .. controls (3.55,-1.275) and (3,-1.225) .. (3,-1.5);
\node[font=\small] at (3.82,-2.0) {$\delta_4^{-1}$};
\draw[line width=0.8pt] (7,0.6)--(7,-2.9);
\draw[line width=0.8pt] (7.42,0.6)--(7.42,-2.9);
\draw[line width=0.8pt] (7.84,0.6)--(7.84,-2.9);
\draw[line width=0.8pt] (8.26,0.6)--(8.26,-2.9);
\draw[line width=0.8pt] (8.68,0.6)--(8.68,-2.9);
\draw[line width=0.8pt] (9.1,0.6)--(9.1,-2.9);
\draw[line width=0.8pt,fill=gray!18] (6.82,0.3) rectangle (7.6,-0.6);
\node[font=\small] at (7.21,-0.15) {$\delta_{r_1}^{s_1}$};
\draw[line width=0.8pt,fill=gray!18] (6.82,-0.85) rectangle (8.44,-1.75);
\node[font=\small] at (7.63,-1.3) {$\delta_{r_2}^{s_2}$};
\draw[line width=0.8pt,fill=gray!18] (6.82,-2) rectangle (9.28,-2.7);
\node[font=\small] at (8.05,-2.35) {$\delta_{r_3}^{s_3}$};
\draw[decorate,decoration={brace,amplitude=4pt},line width=0.5pt] (6.9,0.68)--(9.2,0.68) node[midway,above=4pt,font=\scriptsize] {$r_3$ strands};
\node[font=\small,align=left,anchor=west] at (9.72,-1.2) {then close\\the braid};
\end{tikzpicture}
\end{adjustbox}
\caption{The braids $\delta_4$ and $\delta_4^{-1}$ (left) and the block structure of $\beta(P)$ (right). The $j$th block acts on the first $r_j$ strands.}
\label{fig:delta}
\end{figure}

\begin{definition}[Generalized T-link]\label[definition]{def:tlink}
Let $P=((r_1,s_1),\dots,(r_k,s_k))$ be a list of integer pairs with $k\ge1$. We say that $P$ is \emph{admissible} if
\[
2\le r_1<\cdots<r_k,\qquad s_j>0\quad(j<k),\qquad |s_k|\ge2.
\]
The \emph{generalized T-link} $\TL(P)$ is the closure of $\beta(P)=\delta_{r_1}^{s_1}\cdots\delta_{r_k}^{s_k}$ on $r_k$ strands. The $j$th factor acts on the first $r_j$ strands, as shown in \cref{fig:delta}. We call $r_j$ its \emph{width} and $s_j$ its \emph{exponent}. We say that $P$ is \emph{trivial} if $\TL(P)$ is the unknot.
\end{definition}

Write $C(P)$ for the number of crossings in the braid diagram
specified by an admissible list $P$. Each copy of $\delta_{r_j}$ or
its inverse contributes $r_j-1$ crossings, so
\[
 C(P)=\sum_{j=1}^k(r_j-1)|s_j|,\qquad |P|=r_k+C(P).
\]
Since $|s_k|\ge2$, we have $C(P)\ge 2(r_k-1)\ge r_k$. Hence
$C(P)\le |P|\le 2C(P)$. Thus one may equivalently measure polynomial
time by $C(P)$ on admissible lists.

To see why we may set aside final exponents of absolute value one, first take $k=1$. The closure of $\delta_{r_1}^{\pm1}$ is the unknot. Now suppose $k\ge2$ and $s_k=\pm1$. Each generator $\sigma_i$ with $r_{k-1}\le i<r_k$ occurs exactly once. By cyclically permuting the word when necessary, we can destabilise the last $r_k-r_{k-1}$ strands. On the remaining $r_{k-1}$ strands the braid becomes
\[
\delta_{r_1}^{s_1}\cdots\delta_{r_{k-2}}^{s_{k-2}}
\delta_{r_{k-1}}^{s_{k-1}+s_k}.
\]
If $s_{k-1}+s_k=0$, the resulting braid is still taken on
$r_{k-1}$ strands, since deleting unused strands can change its closure.

Among admissible lists, only those with $s_k\le-2$ can present the
unknot. Indeed, if $s_k\ge2$, the braid is positive. If its closure
is a knot, Stallings' theorem \cite[Theorem~2]{Stallings} gives a fibre surface
with $r_k$ discs and $C(P)$ bands. Since a fibre surface realises
the knot genus, this genus is $(C(P)-r_k+1)/2>0$.

In the offset convention of \cite[Definition~3.8]{dePaivaHuiRodriguez},
the twisting blocks act on the last $r_k$ strands of a braid with
$d+r_k$ strands. The first $d$ strands close to a split $d$-component
unlink in addition to $T(P)$. A presentation of a knot therefore has
$d=0$. The following theorem gives $d=0$ for all links, including split
links.

\begin{theorem}[{de Paiva--Liu \cite[Theorem~1.1 and Section~7]{dePaivaLiuPoly}}]\label{thm:universal}
Every nonempty oriented link in $S^3$ admits a generalized $T$-link
presentation with $d=0$. Given an Artin word of length $\ell$ on
$n$ strands, written letter by letter, one can compute an admissible
list $P$ for its closure in time polynomial in $n+\ell$. The size
$|P|$ is also bounded by a polynomial in $n+\ell$.
\end{theorem}

The parameter transformations of de~Paiva and Liu preserve the offset
of the initial presentation \cite[Theorem~1.1]{dePaivaLiuInfinitely}.
Starting with the list supplied by \cref{thm:universal} therefore gives
infinitely many presentations with $d=0$ for the same link.

The algorithm applied to the four-crossing braid
$(\sigma_1\sigma_2^{-1})^2$ in \cref{fig:braids} produces
\[
\TL\bigl((3,8),(5,1),(7,6),(9,1),(11,4),(18,-7)\bigr),
\]
a presentation of the figure-eight knot on eighteen strands
\cite[Section~8.1, equation~(8.1)]{dePaivaLiuPoly}.

\begin{figure}[htbp]
\centering
\begin{adjustbox}{max width=\linewidth}
\begin{tikzpicture}
\draw[decorate,decoration={brace,amplitude=3pt,mirror},line width=0.5pt] (-0.25,-0.06)--(-0.25,-0.94);
\node[left,font=\small] at (-0.42,-0.5) {$\delta_2^{2}$};
\draw[decorate,decoration={brace,amplitude=3pt,mirror},line width=0.5pt] (-0.25,-1.06)--(-0.25,-2.94);
\node[left,font=\small] at (-0.42,-2) {$\delta_3^{-2}$};
\draw[line width=0.9pt] (1.2,0)--(1.2,-0.5);
\draw[line width=0.9pt] (0.6,0) .. controls (0.6,-0.275) and (0,-0.225) .. (0,-0.5);
\draw[white,line width=3.6pt] (0,0) .. controls (0,-0.275) and (0.6,-0.225) .. (0.6,-0.5);
\draw[line width=0.9pt] (0,0) .. controls (0,-0.275) and (0.6,-0.225) .. (0.6,-0.5);
\draw[line width=0.9pt] (1.2,-0.5)--(1.2,-1);
\draw[line width=0.9pt] (0.6,-0.5) .. controls (0.6,-0.775) and (0,-0.725) .. (0,-1);
\draw[white,line width=3.6pt] (0,-0.5) .. controls (0,-0.775) and (0.6,-0.725) .. (0.6,-1);
\draw[line width=0.9pt] (0,-0.5) .. controls (0,-0.775) and (0.6,-0.725) .. (0.6,-1);
\draw[line width=0.9pt] (0,-1)--(0,-1.5);
\draw[line width=0.9pt] (0.6,-1) .. controls (0.6,-1.275) and (1.2,-1.225) .. (1.2,-1.5);
\draw[white,line width=3.6pt] (1.2,-1) .. controls (1.2,-1.275) and (0.6,-1.225) .. (0.6,-1.5);
\draw[line width=0.9pt] (1.2,-1) .. controls (1.2,-1.275) and (0.6,-1.225) .. (0.6,-1.5);
\draw[line width=0.9pt] (1.2,-1.5)--(1.2,-2);
\draw[line width=0.9pt] (0,-1.5) .. controls (0,-1.775) and (0.6,-1.725) .. (0.6,-2);
\draw[white,line width=3.6pt] (0.6,-1.5) .. controls (0.6,-1.775) and (0,-1.725) .. (0,-2);
\draw[line width=0.9pt] (0.6,-1.5) .. controls (0.6,-1.775) and (0,-1.725) .. (0,-2);
\draw[line width=0.9pt] (0,-2)--(0,-2.5);
\draw[line width=0.9pt] (0.6,-2) .. controls (0.6,-2.275) and (1.2,-2.225) .. (1.2,-2.5);
\draw[white,line width=3.6pt] (1.2,-2) .. controls (1.2,-2.275) and (0.6,-2.225) .. (0.6,-2.5);
\draw[line width=0.9pt] (1.2,-2) .. controls (1.2,-2.275) and (0.6,-2.225) .. (0.6,-2.5);
\draw[line width=0.9pt] (1.2,-2.5)--(1.2,-3);
\draw[line width=0.9pt] (0,-2.5) .. controls (0,-2.775) and (0.6,-2.725) .. (0.6,-3);
\draw[white,line width=3.6pt] (0.6,-2.5) .. controls (0.6,-2.775) and (0,-2.725) .. (0,-3);
\draw[line width=0.9pt] (0.6,-2.5) .. controls (0.6,-2.775) and (0,-2.725) .. (0,-3);
\draw[line width=0.9pt,gray,rounded corners=3pt] (0,-3)--(0,-3.62)--(1.9,-3.62)--(1.9,0.62)--(0,0.62)--(0,0);
\draw[line width=0.9pt,gray,rounded corners=3pt] (0.6,-3)--(0.6,-3.42)--(1.7,-3.42)--(1.7,0.42)--(0.6,0.42)--(0.6,0);
\draw[line width=0.9pt,gray,rounded corners=3pt] (1.2,-3)--(1.2,-3.22)--(1.5,-3.22)--(1.5,0.22)--(1.2,0.22)--(1.2,0);
\node[font=\small] at (0.9,-3.9) {$T((2,2),(3,-2))$};
\draw[line width=0.9pt] (5.6,-0.5)--(5.6,-1);
\draw[line width=0.9pt] (5,-0.5) .. controls (5,-0.775) and (4.4,-0.725) .. (4.4,-1);
\draw[white,line width=3.6pt] (4.4,-0.5) .. controls (4.4,-0.775) and (5,-0.725) .. (5,-1);
\draw[line width=0.9pt] (4.4,-0.5) .. controls (4.4,-0.775) and (5,-0.725) .. (5,-1);
\draw[line width=0.9pt] (4.4,-1)--(4.4,-1.5);
\draw[line width=0.9pt] (5,-1) .. controls (5,-1.275) and (5.6,-1.225) .. (5.6,-1.5);
\draw[white,line width=3.6pt] (5.6,-1) .. controls (5.6,-1.275) and (5,-1.225) .. (5,-1.5);
\draw[line width=0.9pt] (5.6,-1) .. controls (5.6,-1.275) and (5,-1.225) .. (5,-1.5);
\draw[line width=0.9pt] (5.6,-1.5)--(5.6,-2);
\draw[line width=0.9pt] (4.4,-1.5) .. controls (4.4,-1.775) and (5,-1.725) .. (5,-2);
\draw[white,line width=3.6pt] (5,-1.5) .. controls (5,-1.775) and (4.4,-1.725) .. (4.4,-2);
\draw[line width=0.9pt] (5,-1.5) .. controls (5,-1.775) and (4.4,-1.725) .. (4.4,-2);
\draw[line width=0.9pt] (5.6,-2)--(5.6,-2.5);
\draw[line width=0.9pt] (4.4,-2) .. controls (4.4,-2.275) and (5,-2.225) .. (5,-2.5);
\draw[white,line width=3.6pt] (5,-2) .. controls (5,-2.275) and (4.4,-2.225) .. (4.4,-2.5);
\draw[line width=0.9pt] (5,-2) .. controls (5,-2.275) and (4.4,-2.225) .. (4.4,-2.5);
\draw[line width=0.9pt,gray,rounded corners=3pt] (4.4,-2.5)--(4.4,-3.12)--(6.3,-3.12)--(6.3,0.12)--(4.4,0.12)--(4.4,-0.5);
\draw[line width=0.9pt,gray,rounded corners=3pt] (5,-2.5)--(5,-2.92)--(6.1,-2.92)--(6.1,-0.08)--(5,-0.08)--(5,-0.5);
\draw[line width=0.9pt,gray,rounded corners=3pt] (5.6,-2.5)--(5.6,-2.72)--(5.9,-2.72)--(5.9,-0.28)--(5.6,-0.28)--(5.6,-0.5);
\node[font=\small] at (5.3,-3.9) {$\sigma_1\sigma_2^{-1}\sigma_1^{-2}$};
\draw[line width=0.9pt] (9.6,-1)--(9.6,-1.5);
\draw[line width=0.9pt] (8.4,-1) .. controls (8.4,-1.275) and (9,-1.225) .. (9,-1.5);
\draw[white,line width=3.6pt] (9,-1) .. controls (9,-1.275) and (8.4,-1.225) .. (8.4,-1.5);
\draw[line width=0.9pt] (9,-1) .. controls (9,-1.275) and (8.4,-1.225) .. (8.4,-1.5);
\draw[line width=0.9pt] (8.4,-1.5)--(8.4,-2);
\draw[line width=0.9pt] (9,-1.5) .. controls (9,-1.775) and (9.6,-1.725) .. (9.6,-2);
\draw[white,line width=3.6pt] (9.6,-1.5) .. controls (9.6,-1.775) and (9,-1.725) .. (9,-2);
\draw[line width=0.9pt] (9.6,-1.5) .. controls (9.6,-1.775) and (9,-1.725) .. (9,-2);
\draw[line width=0.9pt,gray,rounded corners=3pt] (8.4,-2)--(8.4,-2.62)--(10.3,-2.62)--(10.3,-0.38)--(8.4,-0.38)--(8.4,-1);
\draw[line width=0.9pt,gray,rounded corners=3pt] (9,-2)--(9,-2.42)--(10.1,-2.42)--(10.1,-0.58)--(9,-0.58)--(9,-1);
\draw[line width=0.9pt,gray,rounded corners=3pt] (9.6,-2)--(9.6,-2.22)--(9.9,-2.22)--(9.9,-0.78)--(9.6,-0.78)--(9.6,-1);
\node[font=\small] at (9.3,-3.9) {$\sigma_1^{-1}\sigma_2^{-1}$};
\draw[->,line width=0.5pt] (2.75,-1.5)--(3.55,-1.5);
\draw[->,line width=0.5pt] (6.95,-1.5)--(7.75,-1.5);
\draw[->,line width=0.5pt] (10.9,-1.5)--(11.6,-1.5);
\draw[line width=0.9pt,gray] (12.4,-1.5) circle (0.45);
\node[font=\small] at (12.4,-3.9) {unknot};
\end{tikzpicture}
\end{adjustbox}
\caption{The closed braid for $((2,2),(3,-2))$. A braid relation and a conjugation give the closure of $\sigma_1^{-1}\sigma_2^{-1}$, which admits two successive destabilisations.}
\label{fig:example}
\end{figure}
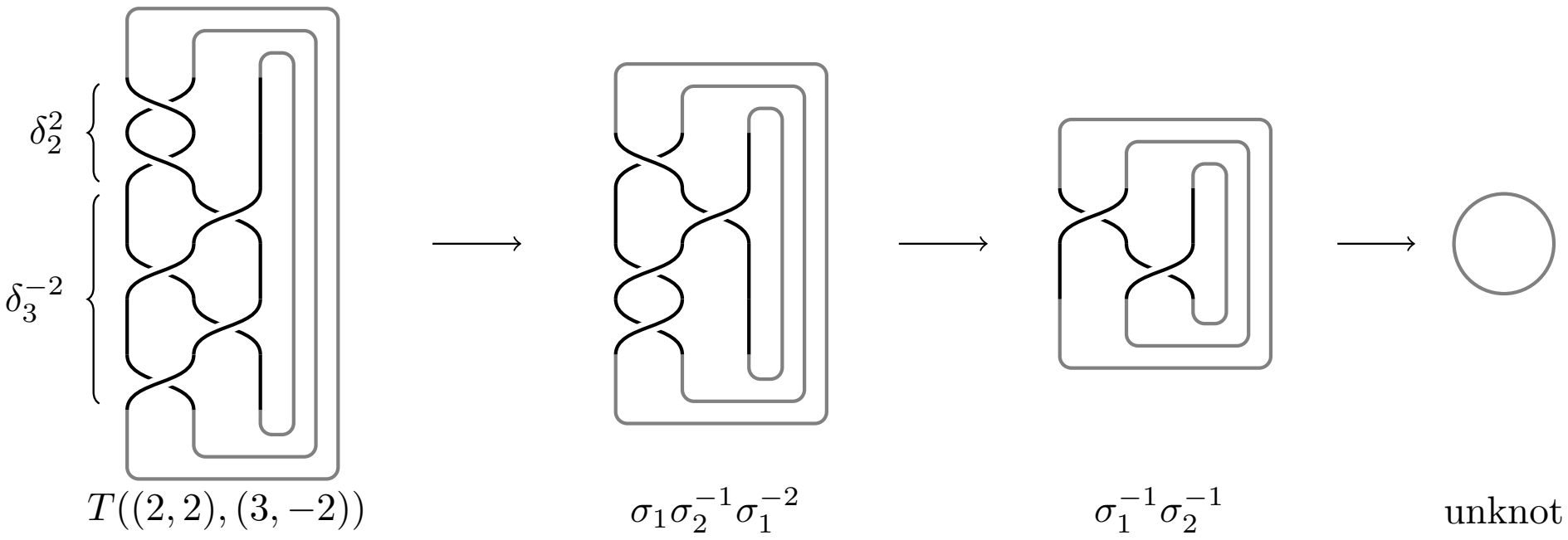

For an example of a trivial list, consider $P=((2,2),(3,-2))$ in \cref{fig:example}. The inverse Artin relation in $B_3$ gives
\[
\begin{aligned}
\beta(P)&=\sigma_1^2(\sigma_1\sigma_2)^{-2}
=\sigma_1^2(\sigma_2^{-1}\sigma_1^{-1}\sigma_2^{-1})\sigma_1^{-1}\\
&=\sigma_1^2(\sigma_1^{-1}\sigma_2^{-1}\sigma_1^{-1})\sigma_1^{-1}
=\sigma_1\sigma_2^{-1}\sigma_1^{-2}.
\end{aligned}
\]
Conjugation gives $\sigma_1^{-2}\beta(P)\sigma_1^2=\sigma_1^{-1}\sigma_2^{-1}$. Two negative destabilisations give the identity braid on one strand, whose closure is the unknot. Changing the final exponent to $-4$ gives the list $P'=((2,2),(3,-4))$. Its closure is a knot with determinant $5$, so it is non-trivial.

\section{Recognising the unknot}\label{sec:algorithms}

In this section we recall some ways of recognising the unknot. These results provide independent ways to check the predictions of a proposed classification.

Haken's work on normal surfaces established that unknot recognition
is decidable \cite{Haken}. Hass, Lagarias and Pippenger showed that
it lies in $\mathsf{NP}$ \cite[Theorem~1.1]{HLP}. In other words,
if a diagram represents the unknot, there is a certificate whose length
and verification time are polynomial in the number of crossings of the
given diagram. Kuperberg established the existence of polynomially
verifiable certificates of non-triviality under the generalised Riemann
hypothesis \cite{Kuperberg}. Lackenby proved the result unconditionally
\cite[Theorem~1.1]{LackenbyCoNP}. Hence unknot recognition lies in
$\mathsf{NP}\cap\mathsf{co\text{-}NP}$.

Lackenby showed that an unknot diagram with $c$ crossings can be
reduced to a circle by at most $(236c)^{11}$ Reidemeister moves
\cite[Theorem~1.1]{LackenbyReidemeister}. Given the sequence of moves,
we can check it one move at a time. The bound alone does not tell us
which move to make next. Dynnikov showed that arc presentations of
the unknot can be simplified without increasing their complexity
\cite{Dynnikov}. Morton gave a four-strand braid with unknotted
closure that cannot be destabilised even after conjugation
\cite{Morton}. Birman and Menasco showed that every closed braid
representing the unknot can be reduced to one strand using
conjugations, exchange moves and destabilisations
\cite[Theorem~1]{BirmanMenascoV}.

In an arXiv preprint, Lackenby presents an algorithm for unknot
recognition based on hierarchies \cite[Corollary~1.2]{LackenbyHierarchies}.
Musick claims to give a polynomial-time algorithm for unknot recognition
via locally minimal bridge presentations \cite[Corollary~1]{Musick}.

The Alexander and Jones polynomials certify non-triviality when they
differ from their values on the unknot \cite{Alexander1928,Jones}.
Kronheimer and Mrowka proved that reduced Khovanov homology detects
the unknot \cite{KronheimerMrowka}. A verified complete hyperbolic
metric of finite volume on the complement also certifies non-triviality.
SnapPy provides routines for verifying such structures
\cite{SnapPy,SnapPyVerification}. Regina can decide whether a
triangulated knot exterior is a solid torus \cite{Regina}.
Burton and Ozlen describe an algorithm implemented in Regina with
an exponential worst-case bound and polynomial-time behaviour in
their experiments \cite{BurtonOzlen}. Knot tables provide further examples of known type
\cite{HTW,Burton350}. These methods allow one to check predictions
independently of the proposed conditions on the parameters.

\section{The classification problem}\label{sec:problem}

We now state the classification problem and use Lee's theorem to show how an explicit description in the parameters can work.

For each $k\ge1$, let $\mathcal P_k$ be the admissible lists in
\cref{def:tlink} with $k$ pairs and $s_k\le-2$. The positive braid genus
formula in \cref{sec:background} shows that every admissible presentation
of the unknot lies in this domain. Thus
\[
   \U_k=\{P\in\mathcal P_k\mid \TL(P)\text{ is the unknot}\}.
\]
In particular, $\U_1$ is empty since $\TL(r,s)$ with $r,|s|\ge2$ is
never the unknot.

\begin{problem}[Uniform classification]\label[problem]{prob:uniform}
For each $k\ge1$, describe $\U_k$ by necessary and sufficient
conditions on the entries of $P$. Is there a single deterministic
algorithm that decides membership in $\U_k$ in time polynomial in
$|P|$, with a bound uniform in $k$?
\end{problem}

One way to formulate a uniform conjecture is to specify families
$\mathcal F_{k,i}$ depending on $k$ and assert that
\[
   \TL(P)\text{ is the unknot}
   \quad\Longleftrightarrow\quad
   P\in\bigcup_{i=1}^{m(k)}\mathcal F_{k,i},
   \qquad P\in\mathcal P_k.
\]
A family may be specified by expressions in integer parameters together
with their ranges, divisibility or congruence conditions, or explicitly
defined recurrences. Isolated lists are allowed. Each description must
specify how membership is determined from the entries of $P$. In
particular, each auxiliary quantity used in the test must be defined
arithmetically, independently of a topological recognition procedure.
We will see in \cref{sec:equivalence} when a description of this kind gives a polynomial-time algorithm.

In Dean's construction \cite[Definition~3.1]{Dean}, $\TL(p,q;r,s)$ is obtained from
the torus knot $\TL(p,q)$ by introducing $s$ full twists on $r$
adjacent strands. For $r\le p$ one may use the first $r$ strands
of the usual $p$-braid. For $p<r\le p+q$ we use the geometric
construction on the torus \cite[Figures~1--2]{ChangDePaivaLan}. Write $F_1=F_2=1$
and $F_{n+2}=F_{n+1}+F_n$ for the Fibonacci numbers.

\begin{theorem}[{Lee \cite[Theorem~1.1]{LeeUnknotted}}]\label{thm:lee}
Let $p,q,r,s$ be integers with $p>q\ge1$, $\gcd(p,q)=1$,
$2\le r\le p+q$ and $s\ne0$. The knot $\TL(p,q;r,s)$ is trivial
if and only if its parameters belong to one of the following families.
\begin{enumerate}[label=\textup{(\arabic*)},leftmargin=2.4em,itemsep=1pt]
\item $(n+1,\,n,\,n+1,\,-1)$ for $n\ge1$.
\item $(n+1,\,n,\,n,\,-1)$ for $n\ge2$.
\item $(mn\pm1,\,n,\,n,\,-m)$ for $m,n\ge2$.
\item $(n,\,1,\,2,\,-1)$ for $n\ge3$.
\item $(4n\pm1,\,n,\,2n,\,-1)$ for $n\ge2$.
\item $(n+1,\,n-1,\,n,\,-1)$ for even $n\ge4$.
\item $(F_{n+1},\,F_{n-1},\,F_n,\,-1)$ for $n\ge4$.
\end{enumerate}
\end{theorem}

For two pairs with only full twists in the first block, Lee's
classification takes the following form.

\begin{proposition}\label[proposition]{prop:lee-lists}
Let $r,R,q,t$ be integers with $2\le r<R$, $t\ge1$ and $q\ge2$,
and put $P=((r,rt),(R,-q))$.
Then $P\in\U_2$ if and only if it belongs to one of the following
families.
\begin{enumerate}[label=\textup{(L\arabic*)},leftmargin=3em,itemsep=1pt]
\item $((n,n),(n+1,-n))$ for $n\ge2$.
\item $((n,mn),(mn\pm1,-n))$ for $m,n\ge2$.
\item $((2n,2n),(4n\pm1,-n))$ for $n\ge2$.
\item $((n,n),(n+1,-(n-1)))$ for even $n\ge4$.
\item $((F_n,F_n),(F_{n+1},-F_{n-1}))$ for $n\ge4$.
\end{enumerate}
\end{proposition}

\begin{proof}
The inverse of $\delta_r^{rt}\delta_R^{-q}$ is
$\delta_R^q\delta_r^{-rt}$, whose closure is $\TL(R,q;r,-t)$.
Inverting a braid takes its unoriented closure to its mirror image, so
the two closures are trivial simultaneously. The full twists induce
the identity permutation. The number of components is therefore
$\gcd(R,q)$, and we may assume $\gcd(R,q)=1$.

The torus parameters of the twisted torus knot can be interchanged
\cite[Lemma~2]{ChangDePaivaLan}. If $q>R$, their normalised order
is $(q,R)$. In every family of \cref{thm:lee}, the twisting width
is at least the smaller torus parameter, whereas $r<R$. Thus only
$R>q$ can occur. With the parameters in this order, families~(1)
and~(4) of \cref{thm:lee} are excluded by $r<R$ and $q\geq2$,
respectively. Substituting $(p,q,r,s)=(R,q,r,-t)$ into the remaining
five families gives precisely \textup{(L1)--(L5)}.
\end{proof}

\begin{example}\label[example]{ex:lee}
The list $((8,8),(13,-5))$ gives a braid on $13$ strands with
$8\cdot7+5\cdot12=116$ crossings. Since
$(8,13,5)=(F_6,F_7,F_5)$, it belongs to \textup{(L5)} and
represents the unknot. Replacing $-5$ by $-4$ yields a knot, since
$\gcd(13,4)=1$. The new list satisfies none of \textup{(L1)--(L5)},
so its closure is non-trivial.
\end{example}

\section{Classification and polynomial-time recognition}\label{sec:equivalence}

For a combinatorial diagram $D$, let $N=c(D)+\mu(D)$, where
$c(D)$ and $\mu(D)$ count the crossings and components of the
input diagram. For a knot, $N=c(D)+1$.

For an admissible list $P$ we use the expanded braid size $|P|$ of
\cref{sec:background}. Polynomial time in $|P|$ is equivalent to
polynomial time for unary parameter input
\cite[Section~10.1]{dePaivaLiuPoly}. A polynomial bound in the
binary length $B(P)$ of the list would be stronger. For example,
$P_t=((2,-(2^t+1)))$ with $t\ge1$ has $B(P_t)=\Theta(t)$ and
$|P_t|=2^t+3$. Compare \cite[Section~10.5]{dePaivaLiuPoly}.

\begin{corollary}[{de Paiva--Liu \cite[Theorem~10.2]{dePaivaLiuPoly}}]\label[corollary]{cor:transfer}
There is a deterministic algorithm that recognises the unknot from
a knot diagram in time polynomial in $N$ if and only if there is a single
deterministic algorithm that takes any admissible list $P$ of $k$
pairs and decides whether $P\in\U_k$ in time polynomial in $|P|$,
with a bound uniform in $k$.
\end{corollary}

\begin{proof}
Given a polynomial-time recogniser for knot diagrams, expand
$\beta(P)$ and reject $P$ if its permutation has more than one cycle.
Otherwise, apply the recogniser to the closure diagram, which has
size $O(|P|)$. These steps take polynomial time in $|P|$.

Conversely, apply Yamada--Vogel braiding \cite{Yamada,Vogel} to a
knot diagram $D$, and apply the braid-to-list algorithm
\cite[Theorem~1.1]{dePaivaLiuPoly} to the resulting Artin word.
The composite conversion produces a list $P$ for the same knot in
time polynomial in $N$, with $|P|$ polynomially bounded in $N$
\cite[Proposition~10.1]{dePaivaLiuPoly}. The uniform membership
test then runs in time polynomial in $N$.
\end{proof}

To rule out deterministic polynomial-time recognition from diagrams,
one would have to exclude every uniform polynomial-time membership
algorithm, including those using topology. A lower bound for one
particular test would leave other algorithms open.

An arithmetic criterion may be easy to implement. For example, to
test \textup{(L5)} in \cref{prop:lee-lists}, check that $t=1$ by
comparing the first exponent with $r$. Starting with $(2,3,5)$,
replace $(a,b,c)$ by $(b,c,b+c)$ while $c<R$. Then compare
the triple with $(q,r,R)$. Since $F_{j+2}\ge2F_j$, this requires
$O(\log R)$ iterations on integers of $O(\log R)$ bits. Including
the cost of reading the list, the test uses
$O(B(P)+(\log R)^2)$ bit operations.

Could one find a linear or nearly linear test in $|P|$ for arbitrary
$k$? The cost of obtaining $P$ depends on the input. Given an Artin
word of length $\ell\ge1$ on $n\ge3$ strands, written letter by letter,
de~Paiva and Liu \cite[Theorem~1.1]{dePaivaLiuPoly} compute the
binary list in $O(\ell)$ integer operations. In their model this takes
$O(\ell L+L^2)$ bit operations, where $L=\lceil\log_2(2+n(\ell+1))\rceil$.

For a diagram $D$, the conversion to a binary list takes
$O(N^4\log(N+1))$ bit operations and gives $|P|=O(N^8)$
\cite[Proposition~10.1]{dePaivaLiuPoly}. A uniform test on this
binary list using $O(|P|^a)$ bit operations for a fixed $a$ would give
a total bound of
\[
                 O\bigl(N^4\log(N+1)+N^{8a}\bigr)
\]
bit operations. In particular, a test linear in $|P|$ would give an
upper bound of $O(N^8)$ for recognition from diagrams.

\begin{proposition}[Uniform generation and membership]\label[proposition]{prop:growth}
Suppose each $\U_k$ is a finite union of families and two fixed
deterministic algorithms satisfy the following conditions for all $k\ge1$.
\begin{enumerate}[label=\textup{(\alph*)},leftmargin=2.2em]
\item Given $k$, the first writes descriptions of all the families
for $\U_k$ in time polynomial in $k$.
\item Given a description of $b$ bits and a list $P$, the second
decides membership in that family in time polynomial in $b+|P|$.
\end{enumerate}
Here time counts bit operations. Then the unknot can be recognised
from knot diagrams in polynomial time.
\end{proposition}

\begin{proof}
Let $p(k)$ bound the time in (a) and let $h$ be a nondecreasing
polynomial bounding the cost in (b). Encode each description using
at least one bit. Since (a) includes writing the output, both the
number of families and the length of each description are at most
$p(k)$. Reading $P$, generating the descriptions and accepting if
any family contains $P$ takes time
\[
 O\bigl(|P|+p(k)+p(k)\,h(|P|+p(k))\bigr).
\]
Since $k<r_k\le |P|$, this is polynomial in $|P|$. The union of
the families equals $\U_k$, so the test is correct. The conclusion
follows from \cref{cor:transfer}.
\end{proof}

A bound of $O(|P|^k)$ is polynomial for each fixed $k$ but gives
no uniform polynomial bound as $k$ varies. \Cref{cor:transfer}
also applies to a uniform test for the union that avoids enumerating
its families.

\section{Testing a proposed classification}\label{sec:strong}

Our aim is to encourage the formulation of plausible mathematical
conjectures concerning the parameters of generalized $T$-links that
represent the unknot. Naturally, one can propose many conditions
that agree with a finite collection of examples. The difficulty lies
in identifying a pattern for which there are convincing reasons to
expect that it holds in general.

A proposed classification should be stated precisely, be consistent
with known results and be supported by mathematical arguments,
computational evidence, or a combination of both. Of particular
interest are conjectures that explain known phenomena and make
correct predictions beyond the examples that led to their formulation.

We do not prescribe a particular method of discovery or a fixed amount
of computational evidence. The following suggestions are intended to
help assess the plausibility of a conjecture and to encourage serious
attempts to find counterexamples.

A geometric argument or a proof for an infinite family can be
compelling even with few computations. For a uniform conjecture, it
helps to say how the conditions depend on $k$ and how to test them
on a given list.

For instance, when restricted to the lists in \cref{prop:lee-lists},
a general classification should recover exactly the families
\textup{(L1)--(L5)}. It would be especially interesting if the same
rule also explained why consecutive Fibonacci numbers occur in
\textup{(L5)}.

Let $\mathcal C_k$ be the set of lists in $\mathcal P_k$
satisfying the proposed conditions. A list in $\U_k\setminus\mathcal C_k$
disproves necessity. A list in $\mathcal C_k$ representing a non-trivial
knot or a link with several components disproves sufficiency. In either
case one can check the closure independently by the methods of
\cref{sec:algorithms}.

One test is to specify finite ranges for $k$, the widths and the
exponents, and to examine every admissible list in those ranges. It is
useful to report separately the numbers of presentations of the unknot,
of non-trivial knots and of links with several components, as well as
the number of cases left undecided.

A particularly informative test of a uniform conjecture is to vary the
number of pairs. Suppose, for example, that the cases $k=2,3,4$ suggest
a rule. What does the same rule predict for $k=5$ and beyond? Recording
the predictions before checking the closures makes it possible to
distinguish these tests from the examples used to formulate the rule.
If a counterexample suggests a revision, one can retain the
counterexample and test the revised conjecture on fresh examples.

Some examples deserve attention even when they occur infrequently in a
sample. Morton's four-strand braid gives a certified unknot
\cite{Morton}. A generalized $T$-link presentation obtained from it
provides a test of necessity. The non-trivial Kinoshita--Terasaka knot
has Alexander polynomial $1$ \cite[Section~4, Theorem~6]{KinoshitaTerasaka}.
Its generalized $T$-link presentations provide tests of sufficiency,
especially for conditions suggested by the Alexander polynomial.

A large computational study might, for instance, examine $10^5$
distinct certified presentations of knots, including $10^3$
presentations of the unknot and $10^3$ presentations of non-trivial
knots on which selected preliminary invariants take the same values
as on the unknot. These figures merely illustrate a possible scale
of investigation. The values of $k$ and the families represented in
a sample can be more informative than its size alone.

Random sampling answers a more specific question. Fix the conjecture,
the sampling distribution and the sample size $m\ge1$ before drawing
the lists. If the draws are independent and the probability of an
incorrect prediction is $p$, the probability of observing no errors
is $(1-p)^m$. When all outcomes are certified and no errors are
observed, the exact one-sided $95\%$ upper confidence limit is
$1-0.05^{1/m}$. The rule of three gives the simpler conservative
bound $3/m$ \cite{HanleyLippmanHand}, since
\[
                 1-0.05^{1/m}<\frac{\ln 20}{m}<\frac{3}{m}.
\]
This bound concerns the error rate under the chosen distribution.
It does not in general apply to samples selected to meet quotas
or to a directed search for counterexamples. Discarding undecided
cases can change the distribution and invalidate the bound.

A plausible conjecture can guide the search for a proof. Establishing
the classification requires proving both necessity and sufficiency for
every admissible list. Whether the resulting conditions admit a uniform
polynomial-time test is a further question.

\section*{Acknowledgements}
Artificial intelligence tools were used to assist with the
exposition of the manuscript. The author takes full
responsibility for its mathematical content.

\bibliographystyle{amsplain}
\bibliography{guess-the-pattern-references}

\end{document}